\documentclass[11pt, reqno]{amsart}
\usepackage[margin=1.1in]{geometry}
\usepackage{amssymb, amsmath}
\usepackage[hidelinks]{hyperref}
\newtheorem{theorem}{Theorem}[section]
\newtheorem{lemma}[theorem]{Lemma}

\theoremstyle{definition}

\theoremstyle{remark}
\newtheorem{remark}[theorem]{Remark}
\numberwithin{equation}{section}

\DeclareMathOperator{\first}{first}
\DeclareMathOperator{\last}{last}

\title{Central intersections with thick sets do not imply strong centrality}
\author{Ujjal Kumar Hom}
\address{Siliguri, Darjeeling District, West Bengal-734425, India}
\email{homujjalkumar@gmail.com / rs\_ujjal@nbu.ac.in}
\subjclass[2020]{Primary 05D10; Secondary  54D35, 03E05.}
\keywords{IP set, thick set, central set, ultrafilter.}
\begin{document}

\begin{abstract}
A subset of a countable semigroup has central intersection with every thick
set if and only if its intersection with every thick set is an IP set. There
is, however, a set of natural numbers that is not strongly central, although its intersection with every thick set is an IP set under addition. Together, these results give a negative answer to a question raised by Bergelson, Hindman, and Strauss in \emph{Strongly central sets and sets of polynomial returns mod 1}, Proc. Amer. Math. Soc., 140 (2012), no.~8,
2671--2686.
\end{abstract}

\maketitle
\section{Introduction}
Ramsey theory is concerned with the existence of structured configurations in arbitrary finite coloring of mathematical objects. One of its central themes is the study of subsets that retain rich combinatorial structure under finite partitions. This has led to the development of several notions of combinatorial largeness, including thick sets, IP sets and central sets. Although these notions are closely related, they capture different aspects of combinatorial structure and have played important roles in the study of partition regularity, recurrence and topological dynamics.

A fundamental result in this direction is Hindman's finite sums theorem \cite{1}, which asserts that whenever the natural numbers are finitely colored, one of the color classes contains all finite sums of distinct terms of some infinite sequence. A set containing such a configuration is called an IP set. More generally, let \(S\) be a semigroup. A subset \(A\) of \(S\) is called an \emph{IP set} if there exists a sequence \(\langle x_n\rangle_{n=1}^{\infty}\) in \(S\) such that
\[
\operatorname{FP}(\langle x_n\rangle_{n=1}^{\infty})
=
\{x_{i_1}x_{i_2}\cdots x_{i_k}:
i_1<i_2<\cdots<i_k,\ k\in\mathbb N\}
\subseteq A.
\]
In the additive setting, the corresponding collection is denoted by \(\operatorname{FS}(\langle x_n\rangle_{n=1}^{\infty})\) and consists of all finite sums of distinct terms of the sequence, taken in increasing order of indices. IP sets therefore contain highly structured configurations and constitute one of the fundamental objects in Ramsey theory.

Another important notion of combinatorial largeness is that of a thick set. A subset \(H\) of a semigroup \(S\) is called \emph{thick} if, for every finite subset \(F\) of \(S\), there exists \(x\in S\) such that \(Fx\subseteq H\). A subset of the natural numbers is thick if and only if it contains arbitrarily long intervals of consecutive numbers. Thick sets play an important role in the study of combinatorial structure in semigroups. In particular, every thick set contains an IP set. The interaction between thick sets and other notions of largeness is therefore a natural subject of investigation.

A particularly significant class of combinatorially rich sets is formed by central sets. The notion of centrality, introduced by Furstenberg in the setting of topological dynamics \cite{2}, has subsequently become an important concept in algebraic and combinatorial Ramsey theory. Central sets possess remarkable combinatorial properties, including the existence of rich finite-sums configurations, as guaranteed by the Central Sets Theorem \cite{6}. An algebraic characterisation of central sets can be obtained through the Stone-\v{C}ech compactification of discrete semigroups.

Let \(\beta S\) denote the Stone-\v{C}ech compactification of a discrete semigroup \(S\), identified with the collection of all ultrafilters on \(S\). For \(A\subseteq S\), write
\[
\overline A=\{p\in\beta S:A\in p\}.
\] The semigroup operation on \(S\) extends to an associative operation on \(\beta S\), making it a compact Hausdorff right-topological semigroup. More precisely, for \(p,q\in\beta S\) and \(A\subseteq S\),
\[
A\in pq
\quad\Longleftrightarrow\quad
\{x\in S:x^{-1}A\in q\}\in p,
\]
$x^{-1}A=\{y\in S: xy\in A\}$.
Here, right-topological means that, for each fixed \(q\in\beta S\), the map \(p\mapsto pq\) is continuous. See \cite{3} for an introduction to the algebraic structure of $\beta S$.

\smallskip A non-empty subset \(I\) of a semigroup \(S\) is called a \emph{left ideal} if \(SI\subseteq I\), a \emph{right ideal} if \(IS\subseteq I\), and a two-sided ideal if it is both a left and a right ideal. A left ideal is said to be \emph{minimal} if it does not contain any proper left ideal. As does in any compact Hausdorff right-topological semigroup, $\beta S$ contains a smallest two-sided ideal, denoted by \(K(\beta S)\). This ideal is the union of all minimal left ideals of \(\beta S\). An element \(p\in S\) is called an \emph{idempotent} if \(pp=p\). An idempotent belonging to \(K(\beta S)\) is called a \emph{minimal idempotent}. A subset \(A\) of \(S\) is called \emph{central} if it belongs to some minimal idempotent of \(\beta S\); equivalently,
\[
\overline A\cap E(K(\beta S))\neq\varnothing,
\]
where \(E(D)\) denotes the collection of idempotents in $D$, for any subset $D$ of a semigroup $S$. It is well known that every central set is an IP set, although the converse does not hold in general. Thus, centrality imposes an additional algebraic restriction beyond the existence of finite-product configurations. The following standard facts will be used frequently; see \cite{7, 3}.
\begin{itemize}
	\item A set is IP if and only if it belongs to an idempotent ultrafilter.
	\item Every non-empty closed subsemigroup of $\beta S$ contains an
	idempotent.
	\item Every left ideal of $\beta S$ contains a minimal left ideal.
	Minimal left ideals are closed, and if $L$ is a minimal left ideal and
	$q\in L$, then $L=\beta S\,q$.
	\item A set $H$ is thick if and only if $\overline{H}$ contains a  minimal left ideal
	of $\beta S$.
\end{itemize}

The relationship between central sets and thick sets becomes particularly interesting when one considers their intersections. A stronger notion of centrality, namely strong centrality, was introduced by Bergelson, Hindman and Strauss in \cite{4}. A subset \(A\) of \(S\) is called \emph{strongly central} if, for every minimal left ideal \(L\) of \(\beta S\), there exists an idempotent \(p\in L\) such that \(A\in p\).  Every strongly central set is central, but the converse need not hold.

Bergelson, Hindman and Strauss established an interesting connection between strong centrality and thick sets. They proved that if \(A\) is strongly central and \(H\) is thick, then \(A\cap H\) is central. Motivated by this result, they raised the following question in \cite[Question~2.3]{4}:

\begin{quote}
	If \(A\cap H\) is central for every thick subset \(H\) of a semigroup \(S\), must \(A\) be strongly central?
\end{quote}

This question provides a natural connection between the combinatorial structure of thick intersections and the algebraic structure of the Stone-\v{C}ech compactification.

In this paper, the above question is investigated through the relationship between central sets and IP sets in intersections with thick sets. The first main result establishes that, for countable semigroups, the centrality of all such intersections is equivalent to the apparently weaker requirement that each intersection be an IP set.

\begin{theorem}\label{thm:main}
	Let \(S\) be a countable semigroup and let \(A\subseteq S\). The following are equivalent:
	\begin{enumerate}
		\item[(i)] \(A\cap H\) is central for every thick set \(H\subseteq S\);
		\item[(ii)] \(A\cap H\) is an IP set for every thick set \(H\subseteq S\).
	\end{enumerate}
\end{theorem}
A related question was recently raised by Blahodatna, Detmold, Glasscock and Le \cite[Question~6.2]{5}, who asked whether the IP property of intersections with every thick set implies their centrality for arbitrary semigroups. They established this equivalence for countable commutative semigroups. But, Theorem \ref{thm:main} extends their result to countable semigroups without any commutativity assumption.

The second main result shows that this intersection property does not imply strong centrality. More precisely, the following is established.

\begin{theorem}\label{thm:main2}
	There exists a set \(A\subseteq\mathbb N\) such that \(A\cap H\) is an IP set for every thick set \(H\subseteq\mathbb N\), but \(A\) is not strongly central.
\end{theorem}

Combining Theorems~\ref{thm:main} and \ref{thm:main2} yields a negative answer, in the additive semigroup of natural numbers $(\mathbb{N},+)$, to \cite[Question~2.3]{4} of Bergelson, Hindman and Strauss. This also establishes the existence of a minimal left ideal \(L\) of \(\beta\mathbb N\) such that 
\[c\ell (E(L))\subsetneq L\cap c\ell (E(K(\beta\mathbb{N}))), \] 
where $c\ell (E(L))$ and $c\ell (E(K(\beta\mathbb{N})))$ represent the closures of $E(L)$ and $E(K(\beta\mathbb{N}))$, respectively. It was already known from the literature that, for every minimal left ideal \(L'\) of \(\beta\mathbb N\), \(c\ell (E(L'))\) is a proper subset of both \(L'\) and \(c\ell (E(K(\beta\mathbb{N})))\) (see \cite[Theorem~6.15.2]{3}). However, the author  is unaware of any result in the literature establishing the existence of a minimal left ideal of $\beta\mathbb{N}$ satisfying the above inclusion. Thus, the negative answer to \cite[Question~2.3]{4} also provides a positive answer to this existence question.
\section{ Proof of the Theorem \ref{thm:main}}
Central sets are IP, so (i) implies (ii) in Theorem \ref{thm:main}. For the
converse, assume (ii) and fix a thick set $H_0\subseteq S$. The following arguments establishes that $A\cap H_0$ is central.

\medskip\noindent$\blacksquare$ \textbf{\emph{An auxiliary set:}} There is a minimal left ideal $L\subseteq\overline{H_0}$. Fix an idempotent $e\in L$. Define
\[
B=\{s\in S: A\in se\}.
\]
Now,
\begin{equation}\label{eq:B}
	B\in r\iff A\in re\qquad\text{for all } r\in\beta S .
\end{equation}
Since $L=\beta S\,e$ and $ee=e$, $re=r$ for all $r\in L$. Hence, by
\eqref{eq:B}, $A\in r$ if and only if $B\in r$, for all $r\in L$. It follows
that $L\subseteq\overline{H}$, where
\[
H=H_0\cap\{s\in S: s\in A\Leftrightarrow s\in B\}.
\]
So $H$ is thick, $H\subseteq H_0$, and
\begin{equation}\label{eq:agree}
	A\cap H=B\cap H .
\end{equation}

\begin{lemma}{\textbf{(The key lemma)}}\label{lem:key}
	If there is an idempotent $p\in\beta S$ with $B\in p$ and
	$\beta S\,p\subseteq\overline{H}$, then $A\cap H_0$ is central.
\end{lemma}

\begin{proof}
	There is a minimal left ideal $J\subseteq\beta S\,p$. Since $e\in L$,
	the set $Jpe$ is a left ideal contained in $L$, so $Jpe=L$ by minimality. As
	$pe\in L$, the set
	\[
	\{r\in J: r\,pe=pe\}
	\]
	is non-empty. It is closed, because $J$ is closed and $r\mapsto r\,pe$ is
	continuous. It is a subsemigroup, since $r\,pe=pe=r'\,pe$ implies
	$rr'\,pe=r\,pe=pe$. So it contains an idempotent $f$, which is minimal
	because $f\in J$.
	
	The fact that $f\in\beta S\,p$ and $pp=p$ implies that  $fp=f$. Therefore
	\[
	fe=fpe=pe .
	\]
	From $B\in p$ and \eqref{eq:B}, one will get $A\in pe=fe$, and then \eqref{eq:B} gives
	$B\in f$. Moreover $f\in J\subseteq\beta S\,p\subseteq\overline{H}$, so $H\in f$. By
	\eqref{eq:agree}, $A\cap H=B\cap H\in f$. Hence $A\cap H_0\in f$, and
	$A\cap H_0$ is central.
\end{proof}

$\blacksquare$ \textbf{\emph{Finding the idempotent:}} It remains to find $p$ as in Lemma~\ref{lem:key}. Enumerate
$S=\{s_1,s_2,\dots\}$, with repetitions if $S$ is finite. For $n\in\mathbb{N}$, let
$F_n=\{s_1,\dots,s_n\}$ and
\[
Q_n=\{t\in S: F_nt\cup F_nF_nt\subseteq H\}.
\]
Then $Q_1\supseteq Q_2\supseteq\cdots$. If $q\in L$, then
$sq\in L\subseteq\overline{H}$, that is, $s^{-1}H\in q$, for every $s\in S$. Since
$Q_n$ is a finite intersection of sets $s^{-1}H$,
\begin{equation}\label{eq:Q}
	Q_n\in q\qquad\text{for all } n\in\mathbb{N} \text{ and } q\in L .
\end{equation}
In particular, every $Q_n$ is nonempty. Let $E=\{g\in S: gg=g\}$. Exactly one
of the following cases occurs.

\medskip\noindent\textbf{Case 1:} \emph{for every $n$ there is $t_n\in Q_n$
	with $F_nt_n\cap A\cap E=\emptyset$.}

Put $G=\bigcup_{n}F_nt_n$. Then $G\subseteq H$, and $G$ is thick because every
finite subset of $S$ is contained in some $F_n$. By the assumption (ii) of Theorem \ref{thm:main}, there is an
idempotent $p$ with $A\cap G\in p$. The ultrafilter $p$ is nonprincipal:
otherwise it would be the principal ultrafilter at an element of
$A\cap G\cap E=\emptyset$.

Let $s\in S$, and choose $N$ with $s\in F_N$. For $n\ge N$ we have
$sF_nt_n\subseteq F_nF_nt_n\subseteq H$, that is, $F_nt_n\subseteq s^{-1}H$.
So $G\setminus s^{-1}H\subseteq\bigcup_{n<N}F_nt_n$ is finite. As $G\in p$ and
$p$ is nonprincipal, $s^{-1}H\in p$, that is, $sp\in\overline{H}$. This holds for
all $s\in S$,  so
$\beta S\,p\subseteq\overline{H}$. Finally, $A\cap G=B\cap G$ by \eqref{eq:agree}, so
$B\in p$. Lemma~\ref{lem:key} applies.

\medskip\noindent\textbf{Case 2:} \emph{there is $m$ such that
	$F_mt\cap A\cap E\neq\emptyset$ for every $t\in Q_m$.}

Now construct $w_1,w_2,\dots$ in $S$ by induction
with
\[
w_n\in Q_{m+n-1}\quad\text{and}\quad w_{n+1}\in w_nS
\qquad\text{for all } n\in \mathbb{N} .
\]
Let $w_1\in Q_m$. Given $w_n$, one will get $w_ne\in L$, so $Q_{m+n}\in w_ne$ by
\eqref{eq:Q}. Hence $\{t: w_nt\in Q_{m+n}\}\in e$ is non-empty. Pick $t_n$ in
this set and let $w_{n+1}=w_nt_n$.

\smallskip\noindent Since $w_n\in Q_m$, for each $n$ some
element of the finite set $F_m$ multiplies $w_n$ on the left into $A\cap E$.
So there are $f\in F_m$ and an infinite set $I\subseteq \mathbb{N}$ with
\[
g_n=fw_n\in A\cap E\qquad\text{for all } n\in I .
\]
If $k<l$ are in $I$, then $w_l=w_ku$ for some $u\in S$. As $g_k=fw_k$ is
idempotent,
\begin{equation}\label{eq:absorb}
	g_kg_l=(fw_k)(fw_k)u=fw_ku=fw_l=g_l .
\end{equation}

\smallskip\noindent For $N\in \mathbb{N}$, let
$T_N=\{g_n: n\in I,\ n\ge N\}$. These sets are nonempty and decreasing, so
there is an ultrafilter $p$ containing all of them. Now check the hypotheses of
Lemma~\ref{lem:key}.
\begin{itemize}
	\item  Let $X\in p$. By
	\eqref{eq:absorb}, ${g_k}^{-1}X\supseteq X\cap T_{k+1}\in p$ for all $k\in I$. Since $T_1\in p$, it follows that $X\in pp$. Therefore,
	$pp=p$. So, $p$ is an idempotent.
	\item For $n\in I$, $w_n\in Q_m$, which implies $g_n\in F_mw_n\subseteq H$. So $g_n\in A\cap H=B\cap H$ by \eqref{eq:agree}. Thus
	$T_1\subseteq B$, and $B\in p$.
	\item  Let $s=s_j\in S$ and
	$N=\max(j,m)$. If $n\in I$ and $n\ge N$, then
	$w_n\in Q_{m+n-1}\subseteq Q_N$, so
	$sg_n=sfw_n\in F_NF_Nw_n\subseteq H$. Thus $T_N\subseteq s^{-1}H$, and
	$T_N\in p$. Consequently, $s^{-1}H\in p$ for all $s\in S$. Hence, $\beta S\,p\subseteq\overline{H}$.
\end{itemize}
By Lemma~\ref{lem:key}, $A\cap H_0$ is central. This completes the proof of
Theorem~\ref{thm:main}.
\section{Proof of the Theorem \ref{thm:main2}}

For each integer $j\ge0$, define $M_j=2^{j+1}-2$. For $j\ge1$, the $j$-th block is the set of binary digit positions \[B_j=\{i\in \mathbb{N}\cup \{0\}: M_{j-1}\le i<M_j\}.\]  Thus, the blocks $(B_j)_{j\geqslant 1}$ form a partition of $\{0,1,2,\dots\}$, and block $B_j$ has $2^j$ positions.

For an integer $n\ge0$, let $n[j]$ denote the integer represented by the binary digits of $n$ in the positions belonging to $B_j$. In particular, $n[j]\in\{0,\dots,2^{2^j}-1\}$, and the binary expansion of $n$ can be written as \[n=\sum_{j\ge1}n[j]\,2^{M_{j-1}}.\]

A \emph{letter} is an ordered pair $\ell=(j,v)$ with $j\ge1$ and $1\le v<2^{2^j}$. The integer $j$ is called the block index of $\ell$, and $v$ is called its value. Also, $\ell$ is said to belong to block $j$. Let $\Lambda$ be the set of all letters. The
\emph{word} of $n\in \mathbb{N}$ is the finite sequence of letters $\ell_1\ell_2\cdots\ell_r$ obtained by listing all pairs
$(j,n[j])$ with $n[j]\ne0$, in increasing order of $j$. Write $\first(n)=\ell_1$ and $\last(n)=\ell_r$.

A set $\Gamma\subseteq\Lambda$ is called a \emph{transversal} if it has at most one letter in each block. In other words, $\Gamma$ contains at most one letter whose first coordinate is any prescribed block index. Every letter $\ell=(j,v)$ codes a finite transversal $\Gamma(\ell)$ in the blocks below $j$, as follows. Let \[c(\ell)=v\bmod 2^{M_{j-1}},\]
and let $\Gamma(\ell)$ be the set of letters occurring in
the word of $c(\ell)$. Since $c(\ell)<2^{M_{j-1}}$, all letters in $\Gamma(\ell)$ belongs to blocks strictly below $j$. In particular, $\Gamma(\ell)=\emptyset$ if $c(\ell)=0$.

\begin{lemma}\label{lem:code}
Let $j\ge1$. Every transversal $\Gamma$ contained in the blocks $1,\dots,j-1$
equals $\Gamma(\ell)$ for at least three letters $\ell$ in block $j$.
\end{lemma}
\begin{proof}
Since $\Gamma$ contains at most one letter from each block, there exists a unique nonnegative integer $c$ whose word consists precisely of the letters belonging to $\Gamma$. Indeed, for each $i\in \mathbb{N}$, define
 \[
c[i]=
\begin{cases}
	v,&\text{if }(i,v)\in\Gamma,\\
	0,&\text{if no letter from block }i
	\text{ belongs to }\Gamma.
\end{cases}
\]
The integer $c$ is therefore uniquely determined by $\Gamma$ and the letters occurring in the word of $c$ are precisely the elements of $\Gamma$. Moreover, since its nonzero block values occur only in blocks $1,\dots, j-1$, so $0\le c<2^{M_{j-1}}$. By the definition of $\Gamma(\ell)$, a letter $\ell=(j,v)$ satisfies $\Gamma(\ell)=\Gamma$ if and only if
\[
v\equiv c\pmod {2^{M_{j-1}}}.
\]
Thus, it remains to determine the integers $v$ satisfying
\[
0\leq v<2^{2^j}
\quad\text{and}\quad
v\equiv c\pmod {2^{M_{j-1}}}.
\]
Since $2^j=M_{j-1}+2$, it follows that $2^{2^j}=2^{M_{j-1}+2}
=4\cdot 2^{M_{j-1}}$. Consequently, by the division algorithm, the possible values of $v$ are precisely $c, c+2^{M_{j-1}}, c+2\cdot 2^{M_{j-1}}, c+3\cdot 2^{M_{j-1}}$. As $c\geq 0$, at least three of the four possible values of $v$ satisfying the required conditions.
\end{proof}
\medskip\noindent$\blacksquare$ \textbf{\emph{Construction of the set $\mathcal{A}$:}} For any two letters \(\ell,\ell'\in\Lambda\), define
\[
P(\ell,\ell')=
\begin{cases}
	1,&\text{if }\ell\in\Gamma(\ell'),\\
	0,&\text{if }\ell\notin\Gamma(\ell').
\end{cases}
\]
If $n\in \mathbb{N}$ has word $\ell_1\cdots\ell_r$, let
\[
  f(n)=\sum_{i=1}^{r-1}P(\ell_i,\ell_{i+1}).
\]
 Hence, $f(n)$ records the parity of the number of consecutive pairs $(\ell_i,\ell_{i+1})$ for which $\ell_i\in\Gamma(\ell_{i+1})$. Define a set 
 \[\boxed{\mathcal{A}=\{n\in \mathbb{N}: f(n) \text{ is odd}\}}.\]  
 
 \smallskip\noindent Now, let \(x,y\in\mathbb N\) satisfy \(x<2^{M_k}\) and \(2^{M_k}\mid y\). Then all nonzero binary digits of \(x\) occur at positions strictly below \(M_k\) and all nonzero binary digits of \(y\) occur at positions at least \(M_k\). Therefore, the binary expansions of \(x\) and \(y\) occupy disjoint sets of digit positions. As a result, no binary carries occur in their sum. Consequently, the word of \(x+y\) is obtained by concatenating the word of \(x\) with the word of \(y\). The consecutive pairs in this concatenated word consist of those occurring within the individual words and the single pair formed at their junction. Therefore,
 \begin{equation}\label{2.1}
 	f(x+y)=f(x)+f(y)+P(\operatorname{last}(x),\operatorname{first}(y)).
\end{equation}
 \begin{theorem}\label{thmain21}
 	For any thick set $H\subseteq \mathbb{N}$, $\mathcal{A}\cap H$ is an IP set.
 \end{theorem}
\begin{proof}
	Let $H\subseteq \mathbb{N}$ be thick. Let's construct $x_1,x_2,\dots\in \mathbb{N}$ inductively such that, for all $j\geq 1$:
	\begin{enumerate}
		\item[(i)] $2^{M_{D_{j-1}}}$ divides $x_j$, and $D_j>D_{j-1}$, where $D_0=0$ and $D_j=\text{ the block index of }\last(x_j)$;
		\item[(ii)] $\Gamma(\first(x_j))=\{\last(x_i): i<j\}$;
		\item[(iii)] $f(x_j) \text{ is odd}$;
		\item[(iv)] $x+x_j\in H$ for all integers $x$ with $0\le x<2^{M_{D_{j-1}}}$.
	\end{enumerate}
	Suppose $x_i$ is defined for $i<j$, and let $D=D_{j-1}$. The letters $\last(x_i)$,
	$i<j$, have different block indexes, all at most $D$, so they form a transversal. By
	Lemma~\ref{lem:code}, there is a letter $a$ having block index $D+1$ with
	$\Gamma(a)=\{\last(x_i):i<j\}$. Let $Q=2^{M_{D+2}}$. As $H$ contains arbitrarily long intervals, there is
	$T\in \mathbb{N}$ with $\{n\in \mathbb{N}: QT\le n<QT+Q\}\subseteq H$. Put $z=QT$. For a letter $b$ with block index $D+2$, let $x_j$ be the number whose word is \[a, b, \text{ followed by the word of }z.\] Since $a$ belongs to block $D+1$, $b$ belongs to block $D+2$, and the letters of $z$ belong to blocks beyond $D+2$, this is a valid word. So, one can write $x_j=z+u$, where $u$ is the integer represented by the letters $a,b$. Therefore, $u+2^{M_D}\leq Q$.  Further, $z\le x_j<z+Q$, and (i), (ii) hold. If $0\le x<2^{M_D}$, then
	$x+x_j<z+Q$. So (iv)
	holds.  It remains to choose $b$ such that
	\[
	f(x_j)=P(a,b)+P(b,\first(z))+f(z) \text{ is odd} .
	\]
	The transversal $\Gamma(\first(z))$ contains at most one letter of block $D+2$.
	Hence, by Lemma~\ref{lem:code}, there is $b$ with $\Gamma(b)=\{a\}$ and
	$P(b,\first(z))=0$, and there is $b'$ with $\Gamma(b')=\emptyset$ and
	$P(b',\first(z))=0$. For these $P(a,b)=1$ and $P(a,b')=0$. So one of the two
	choices gives $f(x_j)$ as an odd number, and (iii) holds.
	
	It is claimed that $x_I=\sum_{i\in I}x_i\in \mathcal{A}\cap H$ for every finite nonempty
	$I\subseteq \mathbb{N}$. Use induction on $|I|$. Let $j=\max I$ and
	$I'=I\setminus\{j\}$. By (i), the binary digits of the integers $x_i$ $(i<j)$, occupy pairwise disjoint blocks, all strictly below block $D_{j-1}+1$. Consequently,  $x_{I'}<2^{M_{D_{j-1}}}$, so $x_I=x_{I'}+x_j\in H$ by
	(iv). If $I'=\emptyset$, then $f(x_I)$ is odd by (iii). Otherwise, let $i=\max I'$. By (i),
	$\last(x_{I'})=\last(x_i)$, which belongs to $\Gamma(\first(x_j))$ by (ii). So (i), the inductive hypothesis and \eqref{2.1} give
	\[
	f(x_I)=f(x_{I'})+f(x_j)+P(\last(x_{I'}),\first(x_j))=\text{ odd }+\text{ odd }+1=\text{ odd } .
	\]
	Hence $\mathcal{A}\cap H$ is an IP set.
\end{proof}

\medskip\noindent$\blacksquare$ \textbf{\emph{Formation of the desired left ideal $\mathcal{Q}$:}} For any $m\in \mathbb{N}$, the union of $m$ transversals has at most $m$
letters in each block, while block $j$ has $2^{2^j}-1$ letters. So $\Lambda$, the set of all letters, is
not a finite union of transversals, and there is an ultrafilter $\lambda$ on
$\Lambda$ that contains no transversal. In particular, $\lambda$ contains no
finite set. Let $\mathcal Q$ be the set of all $q\in\beta \mathbb{N}$ such that
\begin{enumerate}
\item[(1)] $\{n\in \mathbb{N}:\last(n)\in Z\}\in q$ for every $Z\in\lambda$; and
\item[(2)] $\{n\in \mathbb{N}:\last(s+n)=\last(n)\}\in q$ for every $s\in \mathbb{N}$.
\end{enumerate}
\begin{theorem}
	$\mathcal Q$ is a left ideal of $\beta \mathbb{N}$.
\end{theorem}
\begin{proof}
\emph{$\mathcal Q$ is nonempty:} It suffices that the sets in (1) and (2) have
the finite intersection property. Let $Z\in\lambda$ and $s_0\in \mathbb{N}$. Since $Z$ is
infinite and blocks have finitely many letters, there is $(j,v)\in Z$ with
$2^{M_{j-1}}>s_0$. Then $n=v\,2^{M_{j-1}}$ satisfies
$\last(s+n)=\last(n)=(j,v)\in Z$ for all $s\le s_0$.

\emph{$\mathcal Q$ is a left ideal:} Let $q\in\mathcal Q$ and $s\in \mathbb{N}$. Then, for every $Z\in \lambda$, the set \[\{n\in \mathbb{N}:\last(n)\in Z\}\cap \{n\in \mathbb{N}:\last(s+n)=\last(n)\}\in q,\]
which is also a subset of $-s+\{n\in \mathbb{N}:\last(n)\in Z\}$. So, $s+ q$ satisfies (1). If
$s'\in \mathbb{N}$, then the set \[\{n\in \mathbb{N}:\last(s'+s+n)=\last(n)\}\in q,\]
is a subset of $-s+\{n\in \mathbb{N}:\last(s'+n)=\last(n)\}$. Hence, $s+ q$ satisfies (2). Thus
$s+ q\in\mathcal Q$ for all $s\in \mathbb{N}$. Since $\mathcal Q$ is closed in $\beta \mathbb{N}$ and
$p\mapsto p+ q$ is continuous, $p+ q\in\mathcal Q$ for all $p\in\beta \mathbb{N}$.
\end{proof}
\begin{theorem}\label{thmain22}
 No idempotent in $\mathcal Q$ contains $\mathcal{A}$.
\end{theorem}
\begin{proof}
Suppose that
$p\in \mathcal{Q}$, $p+ p=p$, and $\mathcal{A}\in p$. Then 
\begin{equation}\label{2.2}
m \mathbb{N}\in p\text{ for all } m\in \mathbb{N}.
\end{equation}
Let $\Gamma_p=\bigl\{\ell\in\Lambda: \{y\in \mathbb{N}:\ell\in\Gamma(\first(y))\}\in p\bigr\}$. This is a transversal: if $\ell,\ell'\in\Gamma_p$ lie in the same block, then
there is $y$ with $\ell,\ell'\in\Gamma(\first(y))$, so $\ell=\ell'$.

Suppose $x\in \mathbb{N}$. Then $x<2^{M_k}$ for some $k\in \mathbb{N}$. By \eqref{2.1} and \eqref{2.2}, the set
\[\{y\in \mathbb{N}: f(x+y)=f(x)+f(y)+P(\last(x),\first(y))\}\in p,\] because it contains $2^{M_k}\mathbb{N}$. Further, $\{y\in \mathbb{N}: P(\last(x),\first(y))=1\}\in p$
if and only if $\last(x)\in\Gamma_p$. On the other hand, since $\mathcal{A}\in p=p+ p$,
\[
  X=\mathcal{A} \cap \{x\in \mathbb{N}: \{y\in \mathbb{N}:x+y\in \mathcal{A}\}\in p\}\in p.
\]
So, for each $x\in X$, the set
\[\mathcal{A}\cap \{y\in \mathbb{N}:x+y\in \mathcal{A}\}\cap \{y\in \mathbb{N}: f(x+y)=f(x)+f(y)+P(\last(x),\first(y))\}\in p\]
and contained within $\{y\in \mathbb{N}: P(\last(x),\first(y))=1\}$.
Therefore
\[
  X\subseteq\{x\in \mathbb{N}:\last(x)\in\Gamma_p\}.
\]
Consequently, $\{x\in \mathbb{N}:\last(x)\in\Gamma_p\}\in p$. Consider the function $\last:\mathbb{N}\to \Lambda$. Since $p\in \mathcal Q$, $\{n\in \mathbb{N}:\last(n)\in Z\}\in p$ for every $Z\in\lambda$. Since $\last(p)=\{Z\subseteq \Lambda: \{n\in \mathbb{N}:\last(n)\in Z\}\in p\}$ is an ultrafilter on $\Lambda$, so $\last(p)=\lambda$, and hence $\Gamma_p\in\lambda$. This
contradicts the choice of $\lambda$, because $\Gamma_p$ is a transversal.
\end{proof}

Since $\mathcal{Q}$ contains a minimal left ideal of $\beta\mathbb{N}$, it follows from Theorem \ref{thmain21} and Theorem \ref{thmain22} that $\mathcal{A}\cap H$ is IP for any thick set $H\subseteq \mathbb{N}$, but $\mathcal{A}$ is not strongly central. This completes the proof of Theorem \ref{thm:main2}.

\begin{remark}
Together, Theorem \ref{thm:main} and Theorem \ref{thm:main2} provide a negative answer, in $(\mathbb{N},+)$, to the question of Bergelson,
Hindman, and Strauss \cite[Question~2.3]{4}.
\end{remark}
\begin{remark}
	For any minimal left ideal $L\subseteq \mathcal{Q}$, \[\overline{\mathcal{A}}\cap c\ell (E(K(\beta\mathbb{N})))\cap L\neq \emptyset \text{ but } \overline{\mathcal{A}}\cap c\ell (E(L))=\emptyset.\] Therefore, $c\ell (E(L))$ is a proper subset of $L\cap c\ell (E(K(\beta\mathbb{N})))$. 
\end{remark}

\end{document}